\documentclass[11pt,a4paper,reqno]{amsart}
\usepackage[margin=26mm,top=23mm,bottom=24mm]{geometry}
\usepackage[T1]{fontenc}
\usepackage{lmodern,amsmath,amssymb,amsthm,microtype,tikz}
\definecolor{ink}{HTML}{182F40}
\definecolor{horiz}{HTML}{096A92}
\definecolor{vert}{HTML}{B54524}
\definecolor{shade}{HTML}{F4E2BE}
\definecolor{disk}{HTML}{E8F2F3}
\definecolor{linkblue}{RGB}{24,57,91}
\usepackage[colorlinks=true,linkcolor=linkblue,citecolor=linkblue,urlcolor=linkblue]{hyperref}
\newtheorem{theorem}{Theorem}
\newtheorem{lemma}[theorem]{Lemma}
\newtheorem{prop}[theorem]{Proposition}

\newcommand{\dd}{\mathrm d}
\newcommand{\ii}{\mathrm i}
\newcommand{\K}{\mathbf K}
\newcommand{\area}{\operatorname{Area}}
\newcommand{\Sbb}{\mathcal S_b}

\newcommand{\abs}[1]{\lvert#1\rvert}
\newcommand{\chartfigure}{%
\begin{tikzpicture}[font=\small,line cap=round,line join=round,
   edge/.style={line width=1.65pt},outline/.style={line width=.75pt,draw=ink}]
\begin{scope}[scale=1.23]
\fill[fill=shade] (0,0)--(1.5,0)--(1.5,.5)--(.5,.5)--cycle;
\draw[ink!34,densely dashed,thin] (-.5,.5)rectangle(.5,-.5);
\draw[outline] (1.5,.5)--(.5,.5)--(.5,1.5)--(-.5,1.5)--(-.5,.5)--
 (-1.5,.5)--(-1.5,-.5)--(-.5,-.5)--(-.5,-1.5)--(.5,-1.5)--(.5,-.5)--(1.5,-.5)--cycle;
\draw[outline] (1.5,0)--(0,0)--(.5,.5);
\foreach \k in {-1,1}{
 \draw[edge,horiz](1.5*\k,-.5)--(1.5*\k,.5);
 \draw[edge,vert](-.5,1.5*\k)--(.5,1.5*\k);}
\foreach \px/\py/\where/\lab in {0/0/below left/O,1.5/0/right/E,1.5/.5/above right/B,.5/.5/above right/P}
 \fill[ink] (\px,\py)circle(1.25pt) node[\where,inner sep=2pt]{$\lab$};
\end{scope}
\begin{scope}[shift={(3.48,-.77)},scale=1.54]
\def\b{2.279364208}
\filldraw[fill=shade,outline] (0,0)rectangle(\b,1);
\fill[disk] (0,0)--(1,0) arc(0:90:1)--cycle;
\draw[outline] (0,1)--(0,0)--(1,0);
\draw[ink,dash pattern=on 2pt off 1.5pt] (1,0)arc(0:90:1);
\draw[edge,horiz](\b,0)--(\b,1);
\foreach \px/\py/\where/\lab in {0/0/below/0,2.279364208/0/below/b,2.279364208/1/above/b+\ii,0/1/above/\ii}
 \fill[ink] (\px,\py)circle(1.15pt) node[\where,inner sep=3pt]{$\lab$};
\node at (1.53,.50) {$Z$};
\end{scope}
\begin{scope}[shift={(10.68,0)},scale=1.40]
\pgfmathsetmacro{\bb}{2.279364208}
\pgfmathsetmacro{\ex}{sqrt((sqrt(\bb*\bb+1)+\bb)/2)}
\pgfmathsetmacro{\ey}{.5/\ex}
\fill[disk](0,0)circle(1);
\foreach \rot/\col in {0/horiz,90/vert}{
 \begin{scope}[rotate=\rot]
 \foreach \ang in {-77,-60,-40,-20,0,20,40,60,77}{
   \pgfmathsetmacro{\hh}{sin(\ang)}
   \pgfmathsetmacro{\xx}{sqrt((sqrt(\bb*\bb+\hh*\hh)+\bb)/2)}
   \pgfmathsetmacro{\xs}{cos(\ang/2)}
   \draw[\col,line width=.42pt] plot[domain=-45:45,samples=42,variable=\v]
     ({sqrt(2)*sin(\v)*cos(\ang/2)},{sqrt(2)*cos(\v)*sin(\ang/2)});
   \foreach \sig in {-1,1}
    \draw[\col,line width=.42pt] plot[domain=\xs:\xx,samples=24,variable=\v] ({\sig*\v},{.5*\hh/\v});
 }
 \foreach \rs in {0,180}{
  \begin{scope}[rotate=\rs]
   \foreach \sig in {-1,1}
    \draw[outline] plot[domain=0.70710678:\ex,samples=34,variable=\v] (\v,{\sig*.5/\v});
   \draw[edge,\col] plot[domain=-\ey:\ey,samples=18,variable=\v] ({sqrt(\bb+\v*\v)},\v);
  \end{scope}}
 \end{scope}}
\draw[ink,line width=.8pt] (0,0)circle(1);
\foreach \a in {45,135,225,315}\fill[ink](\a:1)circle(1.25pt);
\end{scope}
\end{tikzpicture}}

\title{The extremal metric on the Swiss cross}
\author{Andrea Tamburelli}

\begin{document}

\begin{abstract}
We solve Strebel's extremal length problem for the two families of curves joining
opposite ends of a cross made of five unit squares. In a conformal coordinate
the two open bands of shortest crossings overlap in a round disk. Its Gaussian curvature
is positive and bounded up to the four arcs where it meets the flat wings.
We also compute the minimum area in terms of complete elliptic integrals.
\end{abstract}

\maketitle
\tableofcontents

\section*{Introduction}

Let $X$ be a Riemann surface, possibly with boundary, and let $\Gamma$
be a family of curves on $X$. Recall that one way of computing the
extremal length of $\Gamma$ is to prescribe a lower bound $\ell>0$
on the length of each curve in $\Gamma$. Denoting by $A_\Gamma(\ell)$
the infimum of the areas of all conformal metrics on $X$ satisfying
this condition, we have
\[
  \operatorname{Ext}_X(\Gamma)=\frac{\ell^2}{A_\Gamma(\ell)}.
\]
For instance, when $X$ is a closed surface of positive genus and
$\Gamma$ consists of all noncontractible closed curves on $X$, we
recover the problem of minimizing area in a fixed conformal class
with a prescribed lower bound on the systole.

The latter problem has a rather interesting motivation coming from
the theory of closed strings. In perturbative string theory, the
evolution of a closed string is described by a Riemann surface,
called the \emph{worldsheet}, whose punctures correspond to the
incoming and outgoing strings. In particular, the computation of
scattering amplitudes involves integration over the moduli space
$\mathcal M_{g,n}$ of Riemann surfaces of genus $g$ with $n$ marked
points. One of the fundamental problems in the construction of
a closed string field theory is to decompose $\mathcal M_{g,n}$
into regions corresponding to the various Feynman diagrams of
the theory, in such a way that each conformal structure is counted
exactly once.

In a series of works \cite{Z91,Z93}, Zwiebach proposed a geometric
solution to this problem based on minimal-area conformal metrics.
More precisely, given a punctured Riemann surface $X$, one seeks
a conformal metric of minimal area subject to the condition that
every noncontractible closed curve on $X$ has length at least
$2\pi$. In the presence of punctures, the area is understood in
the sense of reduced area, as in \cite{WZ94}. The choice of the
constant $2\pi$ is a normalization corresponding to the circumference
of a closed string.

The relevance of these metrics to string field theory becomes
particularly apparent when considering their behavior near the
punctures. Under suitable regularity assumptions, Wolf and
Zwiebach \cite{WZ94} showed that each puncture admits a neighborhood
isometric to a flat semi-infinite cylinder of circumference $2\pi$.
Moreover, the minimal-area property is preserved under suitable
plumbing operations. From the physical point of view, these
cylinders describe the free propagation of closed strings, whereas
the complementary regions encode their interactions. In this way,
the geometry of the extremal metric provides a prescription for
constructing the string vertices and propagators of the theory.

In genus zero, the solution to the minimal-area problem is given
by a Jenkins--Strebel quadratic differential \cite{Z91}. In
particular, the extremal metric is flat away from a finite number
of conical singularities, and its regular points are foliated by
closed geodesics of length $2\pi$. In higher genus, however, one
encounters a genuinely different phenomenon. Several families of
closed geodesics realizing the systole may cover the same open
subset of the surface. Understanding the geometry of the extremal
metric in regions where these families intersect is one of the
main difficulties in extending the genus-zero construction to
higher genus \cite{WZ94,HZconvex}. \\


In this paper we solve a problem posed by Strebel in 1991
\cite[\S1 and Ref.~17]{HZ}. Let $\Omega$ be the \emph{Swiss cross}
obtained by taking the interior of the union of the rectangles
\[
 [-3/2,3/2]\times[-1/2,1/2]
 \quad\text{and}\quad
 [-1/2,1/2]\times[-3/2,3/2].
\]
We refer to the four short sides as the \emph{ends} of the cross.
Strebel asked for the conformal metric of least area on $\Omega$
for which every curve joining two opposite ends has length at
least $3$. More precisely, we minimize
$A(\rho)=\int_\Omega\rho^2\,\dd x\,\dd y$ over all nonnegative Borel
densities on $\overline\Omega$ satisfying the length condition for
every rectifiable crossing. The endpoints are free to vary
independently along the two ends. 

The connection between Strebel's problem and the minimal-area
problem arising in string field theory is more direct than one
might initially expect. Indeed, identifying the two pairs of
opposite ends of the Swiss cross by translations, one obtains a
square torus with a square disk removed. As explained by Headrick
and Zwiebach \cite[\S3]{HZ}, the extremal metric on the Swiss cross
descends to the minimal-area metric on this bordered torus subject
to length constraints on the two distinguished homology classes
generating its first homology group. These classes have algebraic
intersection number one. Consequently, any representatives of
the two classes necessarily intersect. The Swiss cross thus
provides a particularly simple setting in which to investigate
the geometry of minimal-area metrics in the presence of
intersecting bands of systolic geodesics. Moreover, varying the
length of the arms of the cross produces a one-parameter family
of bordered Riemann surfaces of interest in open-closed string
field theory \cite{HZ}. 

Headrick and Zwiebach \cite{HZ} studied Strebel's problem numerically.
Their computations suggested that the two bands of shortest crossings
intersect in a positively curved disk, the \emph{dome}, whose complement
consists of four flat \emph{wings}. Our main result gives an explicit
formula for the extremal metric in a conformal coordinate in which
the dome is the unit disk. \\

To state the result, let $\K$ denote the complete elliptic integral
of the first kind and set
\[
 \K(m)=\int_0^{\pi/2}
 \frac{\dd\alpha}{\sqrt{1-m\sin^2\alpha}},
 \qquad
 b=\frac{\K(80/81)}{\K(1/81)},
 \qquad
 L=\pi+2b .
\]

\begin{theorem}\label{main}
There is a conformal coordinate $\zeta$ mapping $\Omega$ onto
$\Sbb=\{w\in\mathbb C:\abs{\operatorname{Re}(w^2)}<b,\
\abs{\operatorname{Im}(w^2)}<1\}$ with $\zeta(0)=0$ and
$\zeta'(0)>0$.
Writing $r=|\zeta|$, the extremal metric is
\begin{equation}\label{metric}
 g_{\min}=\left(\frac{3}{L}\right)^2 g_*,
 \qquad
 g_*=\begin{cases}
 4(2-r^2)\,|\dd\zeta|^2,&r\leq 1,\\
 4r^2\,|\dd\zeta|^2,&r\geq 1 .
 \end{cases}
\end{equation}
The minimizing density is unique up to equality almost everywhere,
and the minimum area is
\begin{equation}\label{area}
 A_{\min}=\frac{36}{\pi+2\,\K(80/81)/\K(1/81)}
          =4.67512973484624\ldots\,.
\end{equation}
\end{theorem}

\begin{center}
\chartfigure\par
\smallskip
\begin{minipage}{.97\linewidth}\small
\textbf{Figure 1.} An octant of the Swiss cross, its image in the
$Z$-plane, and the two families of shortest crossings in the
$\zeta$-plane. The dashed arc gives the boundary of the dome after
taking the square root and reflecting.
\end{minipage}
\end{center}

\medskip

In particular, the density is locally Lipschitz across the four arcs
where the wings meet the dome, although its normal derivative jumps.
The Gaussian curvature stays bounded as one approaches these arcs
from within the dome. Its limiting value is eight times the curvature
at the center. This settles a question raised in \cite[\S5]{HZ}.

\subsection*{Idea of the proof}

Let us return to the difficulty encountered in the Euclidean cross.
In the coordinate constructed in Section~\ref{modulus}, each wing
of $g_*$ is isometric, via $Z=\zeta^2$, to a Euclidean rectangle
with a unit half-disk removed. Thus the horizontal segment at height
$h\in(-1,1)$ in the right wing has length $b-\sqrt{1-h^2}$. To complete
this segment and its mirror image to a crossing of length $L$,
we need an arc in the dome of length $\pi+2\sqrt{1-h^2}$.

Writing $h=\sin t$, we construct in Section~\ref{crossings}
coordinates $(s,t)$ on the dome in which the horizontal and vertical
arcs are obtained by fixing $t$ and $s$, respectively. We prove
that the resulting crossings are shortest by constructing two
$1$-Lipschitz functions whose values on the corresponding opposite
ends differ by $L$. The key point is that the transverse measures determined by the
flat wings now recover the area of the dome exactly. 

\subsection*{Acknowledgment} The author acknowledges support from the Italian Ministry of University and Research (MUR) through the FIS3 project “Geometry and Topology of higher Teichm\"uller spaces”, grant no. FIS-2024-05142.

\subsection*{AI disclosure} The explicit formula for the systolic minimal area metric was found by Chat GPT Astra 6.3. The author then independently wrote Section 2 and 3 verifying the extremal properties of the metric.

\section{The conformal coordinate}\label{modulus}

Consider the octant of the Swiss cross depicted
in Figure~1, which we denote by $Q$. More precisely, $Q$ is
the interior of the quadrilateral with successive vertices
\[
 O=0,\qquad
 E=\frac{3}{2},\qquad
 B=\frac{3+\ii}{2},\qquad
 P=\frac{1+\ii}{2}.
\]
Our first goal is to construct a conformal coordinate on the Swiss
cross adapted to its dihedral symmetries.
Recall that, by the Riemann mapping theorem and Carath\'eodory's
theorem, there exists a conformal diffeomorphism
\[
 f\colon\mathbb H\longrightarrow Q
\]
which extends to a homeomorphism of their closures in the Riemann
sphere. Moreover, up to precomposition by a M\"obius transformation
preserving $\mathbb H$, we may assume that
\[
 f(0)=O,\qquad f(1)=E,\qquad f(\infty)=P.
\]
There is then a unique $a>1$ such that $f(a)=B$.
The points $0,1,a,\infty$ are called the \emph{prevertices}
of the quadrilateral $Q$. Observe that the interior angles of $Q$ at $O,E,B,P$ are,
respectively, $\frac{\pi}{4}, \frac{\pi}{2}, \frac{\pi}{2},\frac{3\pi}{4}$.
Hence, by the Schwarz--Christoffel formula \cite[Ch.~2]{DT},
we have
\[
 f(w)=c_1\int_0^w
 \frac{\dd u}
 {u^{3/4}(1-u)^{1/2}(a-u)^{1/2}},
\]
where $c_1>0$ is determined by the normalization $f(1)=3/2$.
Here and in what follows, we choose the branches of the integrands
to be positive on $(0,1)$ and continue them holomorphically to
$\mathbb H$.

\noindent Let us now consider the rectangle
\[
 R_b=\{Z\in\mathbb C:
       0<\operatorname{Re}(Z)<b,\ 
       0<\operatorname{Im}(Z)<1\}.
\]
There exists a unique $b>0$ for which we can find a conformal
diffeomorphism
\[
 g\colon\mathbb H\longrightarrow R_b
\]
having the same prevertices as $f$. In other words, we require that
\[
 g(0)=0,\qquad g(1)=b,\qquad
 g(a)=b+\ii,\qquad g(\infty)=\ii.
\]
Since all the interior angles of $R_b$ are equal to $\pi/2$,
another application of the Schwarz--Christoffel formula gives
\[
 g(w)=c_2\int_0^w
 \frac{\dd u}{\sqrt{u(1-u)(a-u)}},
\]
where $c_2>0$ is chosen so that the height of the rectangle
is equal to one. The number $b$ is the conformal modulus of the
marked quadrilateral $(Q;O,E,B,P)$.

\noindent By construction, the composition
\[
 Z=g\circ f^{-1}\colon Q_T\longrightarrow R_b
\]
is a conformal diffeomorphism extending continuously to the
boundary and satisfying
\[
 Z(O)=0,\qquad Z(E)=b,\qquad
 Z(B)=b+\ii,\qquad Z(P)=\ii.
\]
In particular, the two edges $OE$ and $OP$, which are contained
in the axes of symmetry of the Swiss cross, are mapped to the
positive real and imaginary axes, respectively. We can now define the desired conformal coordinate by setting $\zeta=\sqrt{Z}$, 
where we choose the branch for which
$0\leq\arg(\zeta)\leq\pi/4$. The advantage of taking the square
root is that the images of $OE$ and $OP$ now meet at an angle
of $\pi/4$, just as in the original quadrilateral.
By the Schwarz reflection principle, $\zeta$ extends across
these two edges and their successive reflections, yielding a
conformal diffeomorphism from the Swiss cross onto
\[
 \Sbb=
 \left\{
 \zeta\in\mathbb C:
 |\operatorname{Re}(\zeta^2)|<b,\quad
 |\operatorname{Im}(\zeta^2)|<1
 \right\}.
\]
Notice that the coordinate is also conformal at the origin.
Indeed, the Schwarz--Christoffel formulas imply that, as $w$
tends to zero,
\[
 f(w)\sim C_1w^{1/4},
 \qquad
 g(w)\sim C_2w^{1/2},
\]
for some positive constants $C_1,C_2$. Consequently,
\[
 Z(z)\sim\frac{C_2}{C_1^2}z^2,
 \qquad
 \zeta(z)\sim\frac{\sqrt{C_2}}{C_1}z.
\]

\noindent In what follows, we will make use of both coordinates $\zeta$
and $Z=\zeta^2$. While $\zeta$ is a global conformal coordinate,
the map
\[
 Z\colon\Sbb\longrightarrow
 \{X+\ii Y\in\mathbb C:|X|<b,\ |Y|<1\}
\]
is a branched covering of degree two, with a unique branch point
at the origin. \\

We are thus left with the problem of determining the conformal
modulus $b$. 

\begin{lemma}\label{bvalue}
The prevertices of the quadrilateral $Q$ are
respectively
\[
 \left(0,1,\frac{81}{80},\infty\right).
\]
In particular, its conformal moduli is
\[
 b=\frac{\K(80/81)}{\K(1/81)}
      =2.27936420796767\ldots,
\]
\end{lemma}

\begin{proof}
It follows from the Schwarz--Christoffel formula for $f$ that
the Euclidean lengths of the sides of $Q$ are obtained by
integrating a common multiple of the line element
\[
 \omega_a(w)=
 \frac{|\dd w|}
 {|w|^{3/4}|w-1|^{1/2}|w-a|^{1/2}}.
\]
In particular, the parameter $a$ is characterized by the
identity
\[
 \frac{\displaystyle\int_0^1\omega_a}
      {\displaystyle\int_1^a\omega_a}
 =
 \frac{|OE|}{|EB|}
 =3.
\]
Indeed, the interior angles of the quadrilateral, together with
the ratio of the lengths of these two adjacent sides, determine
its similarity class.

\noindent Take $a=81/80$. With $Q(w)=256w^2-352w+81$ set
\[
 R(w)=\frac{w(16w-15)^4}{(80w-81)^2},\qquad
 R(w)-1=\frac{(w-1)Q(w)^2}{(80w-81)^2}.
\]
Since $R'=15(16w-15)^3Q(w)/(80w-81)^3$, setting $v=R(w)$ gives
\begin{equation}\label{pullback}
 \frac{|\dd v|}{|v|^{3/4}|1-v|^{1/2}}
   =\frac{15}{\sqrt{80}}\,\omega_a(w).
\end{equation}
The roots $w_\pm=11/16\pm\sqrt{10}/8$ of $Q$ satisfy
$0<w_-<15/16<1<a<w_+$. At $0,w_-,15/16,1$ the successive values of $R$
are $0,1,0,1$, with monotonicity between them. On $[1,a)$ it increases
from one to infinity. Inversion $v\mapsto1/v$ preserves the left side of
\eqref{pullback}, so the intervals $(0,1)$ and $(1,\infty)$ have equal
length for that element. Counting the three traversals gives $OE/EB=3$.

For the rectangle with the same prevertices put $m=1/a$ and $n=1-m$.
Its width and height are proportional, with the same factor, to
\[
 \int_0^1\frac{\dd w}{\sqrt{w(1-w)(1-mw)}}=2\K(m),\qquad
 \int_1^{1/m}\frac{\dd w}{\sqrt{w(w-1)(1-mw)}}=2\K(n).
\]
Use $w=\sin^2\alpha$ and $w=(1-n\sin^2\alpha)^{-1}$, respectively. Their
ratio proves the lemma.
\end{proof}


\section{Calibrations and shortest crossings}\label{crossings}

Throughout this section, we work with the metric $g_*$ of
\eqref{metric} and prescribe length $L=\pi+2b$. We will return to
the original normalization in Section~\ref{optimality}.

\subsection{The four wings}

Recall from Section~\ref{modulus} that the map
\[
 Z=\zeta^2=X+\ii Y
\]
realizes $\Sbb$ as a double cover of the rectangle
$(-b,b)\times(-1,1)$, branched at the origin. Denote by
$\mathbb D\subset\Sbb$ the open unit disk in the $\zeta$-plane.
Since $b>1$, the unit circle in the $Z$-plane is tangent to the
horizontal sides of the rectangle and disjoint from its vertical
sides. Consequently, the complement of the closed unit disk in
the rectangle has two simply connected components, each of which
has two lifts to $\Sbb$. We call the four components of
$\Sbb\setminus\overline{\mathbb D}$ the \emph{wings} of the cross.
Observe that on each wing
\[
 g_*=4|\zeta|^2\,|\dd\zeta|^2=|\dd Z|^2.
\]
Thus each wing is isometric to a Euclidean rectangle of width $b$
and height $2$ with a unit half-disk removed.

It is important to keep track of the two sheets of the covering.
For instance, the right and left wings both project onto
\[
 U_+=\{X+\ii Y: |Y|<1,\quad \sqrt{1-Y^2}<X<b\}.
\]
Reflection in the imaginary axis in the $\zeta$-plane induces
complex conjugation in the $Z$-plane. Hence the horizontal segment
at height $h$ in the right wing corresponds under this reflection
to the segment at height $-h$ in the left wing.

\subsection{Constructing the crossings}

Let $I=(-\pi/2,\pi/2)$ and write $h=\sin t$ with $t\in I$.
The segment in the right wing joins $Z=e^{\ii t}$ to
$Z=b+\ii\sin t$ and has length $b-\cos t$. In order to complete
this segment and its reflection to a horizontal crossing of length
$L$, we wish to join the points
\[
 p_-(t)=-e^{-\ii t/2},\qquad p_+(t)=e^{\ii t/2}
\]
by an arc in the disk of length
\[
 L-2(b-\cos t)=\pi+2\cos t.
\]

Let us explain how one can arrive at both the expression for $g_*$
in the disk and the parametrization of these arcs. Consider, for
the moment, the family of rotationally symmetric metrics
\[
 \rho_c^2\,|\dd\zeta|^2,\qquad
 \rho_c^2=4+c(1-|\zeta|^2),\qquad c>0.
\]
All these metrics agree with the metric on the wings along the
unit circle. The advantage of this choice is that, after a suitable
reparametrization, the geodesic equation becomes linear.
Indeed, identifying $\mathbb C$ with $\mathbb R^2$, the
Euler--Lagrange equation for the length functional is
\[
 \frac{\dd}{\dd s}
 \left(\rho_c\frac{\dot\zeta}{|\dot\zeta|}\right)
 =|\dot\zeta|\,\nabla\rho_c.
\]
Choosing the parameter $s$ so that $|\dot\zeta|=\rho_c/4$, we obtain
\[
 4\ddot\zeta=\frac18\nabla(\rho_c^2)
             =-\frac c4\zeta.
\]
In other words, $\ddot\zeta+\omega^2\zeta=0$, where
$\omega=\sqrt c/4$.

Orient the crossing from left to right. At the two points where
it meets the unit circle, our choice of parameter gives
$|\dot\zeta|=1/2$. Since $\dot Z=2\zeta\dot\zeta$, matching the
horizontal segments requires $\dot Z=-1$ at $p_-(t)$ and
$\dot Z=1$ at $p_+(t)$. The corresponding velocities in the
$\zeta$-plane are
\[
 v_-(t)=\tfrac12 e^{\ii t/2},\qquad
 v_+(t)=\tfrac12 e^{-\ii t/2}.
\]
After a quarter period, the solution with initial position $p_-$
and velocity $v_-$ has position $v_-/\omega$ and velocity
$-\omega p_-$. These are precisely $p_+$ and $v_+$ for every $t$
if we take $\omega=1/2$, or equivalently $c=4$. This gives
$\rho_c^2=4(2-|\zeta|^2)$, as in \eqref{metric}.

The quarter period now has length $\pi$ in the parameter $s$.
Taking the initial time to be $-\pi/2$, the solution is
\[
 \Phi(s,t)=p_-(t)\cos\left(\frac{s+\pi/2}{2}\right)
            +2v_-(t)\sin\left(\frac{s+\pi/2}{2}\right).
\]
Using the addition formulas, we obtain
\begin{equation}\label{param}
 \Phi(s,t)=\sqrt2\left(
 \sin\frac s2\cos\frac t2+
 \ii\cos\frac s2\sin\frac t2\right),
 \qquad (s,t)\in I^2.
\end{equation}
We will verify directly that these arcs give shortest crossings
and that the resulting metric minimizes area among all admissible
conformal metrics.

\subsection{Coordinates on the dome}

We claim that $\Phi$ is a diffeomorphism from $I^2$ onto
$\mathbb D$. Writing $\zeta=\xi+\ii\eta=\Phi(s,t)$, we have
\[
 \xi\pm\eta=\sqrt2\sin\frac{s\pm t}{2},
 \qquad 1-|\zeta|^2=\cos s\cos t.
\]
In particular, $\Phi(I^2)\subset\mathbb D$. Conversely, given
$\zeta\in\mathbb D$, put
\[
 \alpha_\pm=\arcsin\left(\frac{\xi\pm\eta}{\sqrt2}\right).
\]
Since $\sin^2\alpha_++\sin^2\alpha_-=|\zeta|^2<1$, we have
$|\alpha_+|+|\alpha_-|<\pi/2$. It follows that
\[
 s=\alpha_++\alpha_-,\qquad t=\alpha_+-\alpha_-
\]
belong to $I$ and give a smooth inverse to $\Phi$.

We now compute the metric in these coordinates. Set
\[
 D=1+\cos s\cos t,\qquad C=\cos s+\cos t.
\]
Differentiating \eqref{param} gives
\[
 4|\dd\zeta|^2
 =D(\dd s^2+\dd t^2)-2\sin s\sin t\,\dd s\,\dd t.
\]
Since $D=2-|\zeta|^2$, the speed of a coordinate curve in either
direction is $D$ with respect to $g_*$. Integrating these speeds
from the coordinate axes, we obtain the functions
\[
 H(s,t)=s+\sin s\cos t,\qquad
 V(s,t)=t+\cos s\sin t.
\]
The following observation will be used in both parts of the
proof of Theorem~\ref{main}. We have
\[
 \dd H=D\,\dd s-\sin s\sin t\,\dd t,\qquad
 \dd V=D\,\dd t-\sin s\sin t\,\dd s.
\]
Using $D^2-\sin^2s\sin^2t=C^2$ and completing the square in
either order gives
\begin{equation}\label{split}
 g_*=\dd H^2+C^2\,\dd t^2
    =\dd V^2+C^2\,\dd s^2,
 \qquad
 \dd A_*=DC\,\dd s\,\dd t .
\end{equation}
In particular, both $\dd H$ and $\dd V$ have unit norm with
respect to $g_*$. Moreover, along an arc with $t$ fixed and $s$
increasing, the change in $H$ is precisely its length. The
analogous statement holds for $V$ along the arcs with $s$ fixed.

\subsection{The length constraints}

For $h=\sin t$, denote by $\gamma_h$ the curve obtained by
extending $s\mapsto\Phi(s,t)$ along the two horizontal segments
described above. Since $\Phi(-t,s)=\ii\Phi(s,t)$, rotation through
$\pi/2$ gives a second family of crossings $\ii\gamma_h$.

\begin{prop}\label{calibrate}
Every curve joining opposite ends of the cross has $g_*$-length
at least $L$. Equality holds for each of the curves $\gamma_h$
and $\ii\gamma_h$, where $-1<h<1$.
\end{prop}

\begin{proof}
We first extend $H$ and $V$ to the four wings so that their
differentials have norm at most one. On the arc $s=\pi/2$
bounding the right wing, we have
\[
 \zeta=e^{\ii t/2},\qquad Z=e^{\ii t},\qquad
 H=\frac\pi2+\cos t,\qquad V=t.
\]
We may therefore extend the two functions to the right wing by
setting
\[
 H=\frac\pi2+X,\qquad V=\arg Z,
 \qquad -\frac\pi2\leq\arg Z\leq\frac\pi2.
\]
Since the metric on this wing is $|\dd Z|^2$, we obtain
\[
 |\dd H|_{g_*}=1,\qquad
 |\dd V|_{g_*}=\frac1{|Z|}\leq1.
\]

In fact, the differentials agree along the open arc where the
two expressions meet. To see this, observe that
\[
 Z=\Phi(s,t)^2=\cos t-\cos s+\ii\sin s\sin t.
\]
At $s=\pi/2$ we have $Z_s=1$ and $Z_t=\ii e^{\ii t}$.
Using $\dd X=\operatorname{Re}(\dd Z)$ and
$\dd\arg Z=\operatorname{Im}(\dd Z/Z)$, we obtain, respectively,
\[
 \dd s-\sin t\,\dd t,\qquad
 \dd t-\sin t\,\dd s,
\]
in agreement with the formulas on the disk.

On the disk, rotation through $\pi/2$ acts on $(H,V)$ by
$(H,V)\mapsto(-V,H)$. We use this rule to extend both functions
to the remaining wings. The extensions are continuous on
$\overline{\Sbb}$ and satisfy the same differential bounds.
At the four points of tangency the values agree by continuity
from the disk.

It follows that, for every rectifiable arc $\gamma$ with endpoints
$p$ and $q$,
\[
 |H(q)-H(p)|\leq\ell_*(\gamma),\qquad
 |V(q)-V(p)|\leq\ell_*(\gamma),
\]
where $\ell_*$ denotes length in $g_*$. These inequalities also
hold on the original polygon by pulling back the functions and
the metric. For a curve passing through a reentrant corner, we
may discard the portion between its first and last visits to
that corner. Repeating this for the other corners and using
continuity at the endpoints of the remaining arcs gives the
same inequalities.

Now $H$ is constant on the left and right ends, with values
$-b-\pi/2$ and $b+\pi/2$, respectively. Hence every horizontal
crossing has length at least $2b+\pi=L$, independently of the
choice of its endpoints. The function $V$ gives the vertical
length constraint.

Finally, by \eqref{split},
\[
 \ell_*(\gamma_h)
 =2(b-\cos t)+\int_{-\pi/2}^{\pi/2}
 (1+\cos s\cos t)\,\dd s
 =2(b-\cos t)+\pi+2\cos t=L.
\]
The same conclusion holds for $\ii\gamma_h$ by rotation.
\end{proof}

\section{Minimality and curvature}\label{optimality}

\subsection{Decomposing area along shortest crossings}

Let us return to the difficulty encountered in the introduction.
In the Euclidean cross, integration along the two families of
straight segments counts the central square twice. We will see
that, for the metric $g_*$, the two families constructed in
Section~\ref{crossings} account for complementary fractions of
the area of the dome.

\begin{prop}\label{balance}
Denote by $\dd\ell_*$ and $\dd A_*$ the length and area elements
of $g_*$. For every nonnegative Borel function $f$ on
$\overline{\Sbb}$ we have
\begin{equation}\label{fubini}
 \int_{\Sbb}f\,\dd A_*=
 \int_{-1}^1\left(
 \int_{\gamma_h}f\,\dd\ell_*+
 \int_{\ii\gamma_h}f\,\dd\ell_*\right)\dd h .
\end{equation}
\end{prop}

\begin{proof}
Consider first the right wing $W_R$. In the coordinate $Z$ the
curves $\gamma_h$ are horizontal segments at height $Y=h$.
Denoting by $\psi_R$ the inverse of $Z$ on this wing, we have
\[
 \int_{-1}^1\int_{\gamma_h\cap W_R}f\,\dd\ell_*\,\dd h
 =
 \int_{-1}^1\int_{\sqrt{1-h^2}}^b
 f\big(\psi_R(X+\ii h)\big)\,\dd X\,\dd h
 =\int_{W_R}f\,\dd A_* .
\]
On the left wing the same computation applies with $Y=-h$.
Rotating by $\pi/2$ gives the corresponding identities on the
other two wings for the family $\ii\gamma_h$.

It remains to consider the disk. Along the horizontal arcs $t$
is constant and $\dd\ell_*=D\,\dd s$ for increasing $s$.
Since $h=\sin t$, we obtain
\[
 \int_{-1}^1\int_{\gamma_h\cap\mathbb D}
 f\,\dd\ell_*\,\dd h
 =\int_{I^2}(f\circ\Phi)\,D\cos t\,\dd s\,\dd t.
\]
Recall that rotation acts on the coordinates by
$(s,t)\mapsto(-t,s)$. Thus the vertical arc belonging to
$\ii\gamma_h$ has $s$ constant and $h=-\sin s$. Consequently,
\[
 \int_{-1}^1\int_{\ii\gamma_h\cap\mathbb D}
 f\,\dd\ell_*\,\dd h
 =\int_{I^2}(f\circ\Phi)\,D\cos s\,\dd s\,\dd t.
\]
Adding the two expressions, we recover
\[
 \int_{I^2}(f\circ\Phi)\,D(\cos s+\cos t)\,\dd s\,\dd t
 =\int_{\mathbb D}f\,\dd A_*
\]
by \eqref{split}. The four intervening arcs have zero area and
meet each of the crossings under consideration in finitely many
points. This proves \eqref{fubini}.
\end{proof}

In particular, at a point $\Phi(s,t)$ of the dome, the horizontal
and vertical families contribute, respectively, the fractions
\[
 \frac{\cos t}{\cos s+\cos t}
 \qquad\text{and}\qquad
 \frac{\cos s}{\cos s+\cos t}
\]
of the area element. At the center each family contributes half
the area. As we approach the interior of the arc bounding the
right wing, the horizontal contribution tends to one and the
vertical contribution tends to zero.

\subsection{Proof of minimality}

\begin{proof}[Proof of Theorem~\ref{main}]
Taking $f=1$ in Proposition~\ref{balance} and using
Proposition~\ref{calibrate}, we obtain
\[
 \area(g_*)=\int_{-1}^1(L+L)\,\dd h=4L.
\]
Let us now consider any conformal metric of finite area satisfying
the same length constraints as $g_*$. Write its length element
as $f\,\dd\ell_*$, where $f$ is a nonnegative Borel function.

To be precise, if the competing metric is given on the original
polygon by $\sigma(z)|\dd z|$ and $g_*=\rho_*^2|\dd\zeta|^2$, put
\[
 f(\zeta(z))=
 \frac{\sigma(z)}{\rho_*(\zeta(z))|\zeta'(z)|}
\]
in the interior. By conformal change of variables, its area is
$\int_{\Sbb}f^2\,\dd A_*$. Moreover, for $|h|<1$ the curves
$\gamma_h$ and $\ii\gamma_h$ pull back to rectifiable crossings
avoiding the vertices of the polygon. Hence their lengths in
the competing metric are at least $L$. The values assigned to
$f$ at the endpoints do not affect these integrals.

Applying Proposition~\ref{balance} once more gives
\[
 \int_{\Sbb}f\,\dd A_*
 \geq\int_{-1}^1(L+L)\,\dd h
 =4L=\area(g_*).
\]
In particular, $\int_{\Sbb}(f-1)\,\dd A_*\geq0$. Expanding the
square, we obtain the quantitative estimate
\begin{equation}\label{stability}
 \begin{aligned}
 \area(f^2g_*)-\area(g_*)
 &=\int_{\Sbb}(f-1)^2\,\dd A_*
   +2\int_{\Sbb}(f-1)\,\dd A_*\\
 &\geq\int_{\Sbb}(f-1)^2\,\dd A_* .
 \end{aligned}
\end{equation}
Thus $g_*$ minimizes area and equality forces $f=1$ almost
everywhere. Notice that we have made no symmetry assumption on
the competing metric.

Finally, Lemma~\ref{bvalue} gives
$b=\K(80/81)/\K(1/81)$. Multiplying lengths by $3/L$ yields
the metric in \eqref{metric}, whose area is
\[
 A_{\min}=\left(\frac3L\right)^2 4L
 =\frac{36}{\pi+2\,\K(80/81)/\K(1/81)}.
 \qedhere
\]
\end{proof}

\subsection{The geometry of the dome}

The coordinates constructed in Section~\ref{crossings} also
determine the region where the two bands of shortest crossings
intersect. Indeed, each point of $\mathbb D$ lies on precisely
one arc of each of our two families, and these arcs intersect
transversely since $\Phi$ is a diffeomorphism. On the other hand,
$|\dd V|_{g_*}<1$ in the interiors of the right and left wings.
A vertical crossing entering either wing would therefore have
length strictly greater than the change in $V$, which is $L$.
The analogous assertion holds for horizontal crossings in the
top and bottom wings. Thus the two open bands intersect precisely
in $\mathbb D$.

We now compute the Gaussian curvature. Write
$g_*=e^{2u}|\dd\zeta|^2$, where
\[
 u(r)=
 \begin{cases}
 \log 2+\tfrac12\log(2-r^2),&r\leq1,\\
 \log 2+\log r,&r\geq1.
 \end{cases}
\]
In the disk, the Euclidean Laplacian of $u$ is
\[
 \Delta u
 =\frac1r\frac{\dd}{\dd r}\left(r u'(r)\right)
 =\frac1r\frac{\dd}{\dd r}
   \left(-\frac{r^2}{2-r^2}\right)
 =-\frac4{(2-r^2)^2}.
\]
It follows from the conformal curvature formula that
\[
 K_{g_{\min}}(\zeta)
 =-\left(\frac L3\right)^2e^{-2u}\Delta u
 =\left(\frac L3\right)^2\frac1{(2-|\zeta|^2)^3},
 \qquad |\zeta|<1.
\]
In particular, the curvature is strictly positive and increases
with the distance from the origin in the $\zeta$-plane. Its
one-sided limit at the crease is finite and equals eight times
its value at the center. This answers the question raised by
Headrick and Zwiebach in \cite[\S5]{HZ}.

There is also a singular contribution to the curvature along
the four arcs where the wings meet the dome. Indeed, $u$ is
continuous across the unit circle, whereas
\[
 u'(1^-)=-1,\qquad u'(1^+)=1.
\]
Thus the conformal density is locally Lipschitz across each open
arc and fails to be differentiable there. The curvature measure
is invariant under constant rescaling and is given in the interior
of $\Sbb$ by $-\Delta u$ in the sense of distributions.
Integrating by parts on the two sides of the circle, the jump
of the radial derivative contributes
\[
 -\big(u'(1^+)-u'(1^-)\big)\,\dd\theta=-2\,\dd\theta
\]
along the unit circle, where $\theta=\arg\zeta$. Each wing meets
the dome along a quarter-circle and hence contributes $-\pi$.
On the other hand, the smooth curvature of the dome integrates to
\[
 \int_{\mathbb D}K_{g_{\min}}\,\dd A_{g_{\min}}
 =-2\pi\int_0^1\frac{\dd}{\dd r}(ru'(r))\,\dd r
 =2\pi.
\]


\begin{thebibliography}{DLMF} 

\bibitem[DT02]{DT} T.~A. Driscoll and L.~N. Trefethen,
\emph{Schwarz--Christoffel Mapping},
Cambridge Univ. Press, 2002.


\bibitem[HZ20a]{HZconvex}
M.~Headrick and B.~Zwiebach,
\emph{Convex programs for minimal-area problems},
Comm. Math. Phys. \textbf{377} (2020), 2217--2285.

\bibitem[HZ20b]{HZ} M.~Headrick and B.~Zwiebach,
\emph{Minimal-area metrics on the Swiss cross and punctured torus},
Comm. Math. Phys. \textbf{377} (2020), 2287--2343.

\bibitem[OD]{DLMF} A.~B. Olde Daalhuis, \emph{Hypergeometric function},
NIST DLMF.

\bibitem[Zw91]{Z91}
B.~Zwiebach, \emph{How covariant closed string theory solves a minimal area problem},
Comm. Math. Phys. \textbf{136} (1991), 83--118.

\bibitem[Zw93]{Z93}
B.~Zwiebach,
\emph{Closed string field theory: Quantum action and the
Batalin--Vilkovisky master equation},
Nuclear Phys. B \textbf{390} (1993), 33--152.

\bibitem[WZ94]{WZ94}
M.~Wolf and B.~Zwiebach,
\emph{The plumbing of minimal area surfaces},
J. Geom. Phys. \textbf{15} (1994), 23--56.

\end{thebibliography}
\end{document}